\documentclass[a4paper,12pt]{article}
\usepackage[T1]{fontenc}
\usepackage{lmodern,amsmath,amssymb,amsthm}
\usepackage{cite}
\usepackage[margin=1in]{geometry}
\usepackage{xcolor,tikz,indentfirst}
\newtheorem{thm}{Theorem}[section]
\newtheorem{lem}[thm]{Lemma}
\newtheorem{cor}[thm]{Corollary}
\newcommand{\step}[1]{\par\smallskip\noindent\textit{#1.}\enspace}
\newcommand{\db}{d_b}
\newcommand{\I}{I(G)}
\newcommand{\geqs}{\geqslant}
\newcommand{\leqs}{\leqslant}
\makeatletter
\renewcommand{\section}{\@startsection{section}{1}{\z@}%
 {3ex plus .6ex minus .2ex}{1.4ex plus .2ex}{\normalfont\large\bfseries}}
\makeatother
\tikzset{point/.style={circle,draw=black,fill=white,inner sep=0pt,minimum size=4pt},
  aux/.style={point,fill=black},inv/.style={line width=1.35pt}}
\title{\textbf{$b$-invariant Edges in Claw-Free Bricks}}
\author{Luyi Zhuang\thanks{E-mail: \texttt{1103342544@qq.com}}\\
	{\small School of Mathematics and Statistics, Minnan Normal University,}\\
	{\small Zhangzhou, China}\\
}
\date{}
\begin{document}
\maketitle
\begin{abstract}
An edge $e$ of a brick $G$ is \emph{$b$-invariant} if $G-e$ is matching
covered and has exactly one brick in its tight cut decomposition.
Let $G$ be a claw-free brick of order $n\geqs8$. We prove that $G$ has
at least $n-3$ $b$-invariant edges if $n<12$, and at least $3n/4$ otherwise. Both bounds are sharp.
The key local result is that, at any vertex $u$ of degree at least four, the neighbors $v$ for which $uv$ is not $b$-invariant form an independent set. We also show that the uniform bound $5n/8$ is attained by
exactly one graph, which has eight vertices.

\end{abstract}

\section{Introduction}

All graphs are finite and simple unless otherwise specified.
We follow Bondy and Murty~\cite{r1} for standard terminology.
A \emph{matching} is a set of pairwise disjoint edges.
It is \emph{perfect} if it covers every vertex.
A connected graph with at least two vertices is
\emph{matching covered} if every edge belongs to a perfect matching.
For $\emptyset\ne X\subsetneq V(G)$, let $\overline{X}=V(G)\setminus X$.
The \emph{cut} $\partial_{G}(X)$ consists of all edges joining $X$ to $\overline{X}$. We omit the subscript when the graph is clear.
The sets $X$ and $\overline{X}$ are the \emph{shores} of the cut.
A cut is \emph{tight} if every perfect matching meets it in exactly one edge and \emph{nontrivial} if each shore has at least two vertices. A matching covered graph with no nontrivial tight cut is a \emph{brace} if it is bipartite and a \emph{brick} otherwise.

In a matching covered graph $G$, contracting either shore of a nontrivial tight cut yields a matching covered graph.
We delete loops and retain parallel edges.
Iterating this operation on both contractions gives a
\emph{tight cut decomposition} into bricks and braces.
By Lov\'asz's theorem~\cite{r8}, the resulting list is unique up to edge multiplicities. Let $b(G)$ be the number of bricks in this list.

An edge $e$ of a matching covered graph $G$ is \emph{removable} if $G-e$ is matching covered. A removable edge $e$ is \emph{$b$-invariant} if $b(G-e)=b(G)$. Lov\'asz~\cite{r7}
proved that every brick other than $K_4$ and the triangular prism has a
removable edge. For such bricks, de Carvalho, Lucchesi and Murty~\cite{r2}
obtained the lower bound $\Delta(G)-2$ on the number of removable edges, where $\Delta(G)$ is the maximum degree of $G$.
A vertex is \emph{cubic} if its degree is three and \emph{noncubic} otherwise. A graph is \emph{cubic} if every vertex is cubic. Lu and Qian~\cite{r10} proved that every cubic brick $G$ other than $K_{4}$ and the triangular prism has a matching of at least $|V(G)|/8$ removable edges.

De Carvalho, Lucchesi and Murty~\cite{r3,r4} proved that every brick
other than $K_4$, the triangular prism and the Petersen graph has a $b$-invariant edge. A cubic brick is \emph{essentially $4$-edge-connected} if it has no nontrivial cut of size three. A brick $G$ is \emph{near-bipartite} if there exist distinct edges $e,f$ such that $G-e-f$ is bipartite and matching covered. For essentially $4$-edge-connected cubic bricks, Kothari et al.~\cite{r6} and Lu, Feng and Wang~\cite{r9} obtained linear lower bounds on the number of $b$-invariant edges in the non-near-bipartite and near-bipartite cases, respectively.
A \emph{claw} is an induced copy of $K_{1,3}$. A graph is \emph{claw-free} if it contains no claw.

By Edmonds, Lov\'asz and Pulleyblank~\cite{r5}, a graph is a brick if and only if it is $3$-connected and deleting any two distinct vertices leaves a graph with a perfect matching. For claw-free graphs we use the following result of Plummer~\cite{r11}.

\begin{thm}\label{thm:plummer}
Every $3$-connected claw-free graph of even order is a brick.
\end{thm}

For a claw-free brick $G$ of order $n\geqs8$, let $\I$ denote its set of $b$-invariant edges. For each vertex $u$, let $d(u)$ denote its degree and $d_{b}(u)$ the number of $b$-invariant edges incident with $u$. Wu, Lu and Zhang~\cite{r13} proved that $G$ has at least $5n/8$ removable edges. Xue and Lu~\cite{r14} proved that $|\I|\geqs3n/8$. For the subclass of minimal bricks, in which deleting any edge destroys the brick property, Chen and Ma~\cite{r15} obtained $|\I|\geqs n$. Our main result applies
without the minimality assumption.

\begin{thm}\label{thm:main}
Let $G$ be a claw-free brick of order $n\geqs8$. Then
\[
 |\I|\geqs
 \begin{cases}
       n-3,& n=8,10,\\
       3n/4,& n\geqs12.
 \end{cases}
\]
\end{thm}

Xue and Lu~\cite{r14} proved that $d_{b}(u)\geqs d(u)-3$ whenever $d(u)\geqs4$.
In Section~\ref{sec:local}, we improve this lower bound
to $d(u)-2$ by proving a local independence theorem.
In Section~\ref{sec:global}, we prove Theorem~\ref{thm:main} and establish its sharpness.
\section{Barriers and separating sets}\label{sec:pre}

Unless otherwise stated, $G$ is a claw-free brick of order $n\geqs8$ in Sections~\ref{sec:pre}--\ref{sec:global}.
We write $H-uv$ for edge deletion and $H-S$ for deletion of a vertex set $S$.
Write $N(u)$ for the neighborhood of $u$ and $N[u]=N(u)\cup\{u\}$.
For $X\subseteq V(G)$, $G[X]$ is the subgraph induced by $X$ and $N(X)$ consists of the vertices outside $X$ adjacent to a vertex of $X$.
We say that $X$ spans an edge if $G[X]$ contains an edge. A component is \emph{odd} if it has odd order and \emph{nontrivial} if it has at least two vertices.

We first record a consequence of Lov\'asz's tight cut
decomposition theorem~\cite{r8}.

\begin{lem}\label{lem:tight-bricks}
	Let $H$ be a matching covered graph. If both shores of a tight
	cut of $H$ contain odd cycles, then $b(H)\geqs2$.
\end{lem}
\begin{proof}
	Each tight cut contraction contains an odd cycle.
	A graph that decomposes only into braces is bipartite, since the two colorings can be aligned across each tight cut.
	Thus each contraction contributes at least one brick.
\end{proof}

In a graph $H$ with a perfect matching, a set $B$ is a \emph{barrier} if $H-B$ has exactly $|B|$ odd components. An edge in no perfect matching is \emph{forbidden}. The next lemma is a consequence of Tutte's theorem~\cite{r12}.

\begin{lem}[{\cite[Lemma~7]{r14}}]\label{lem:forbidden}
	Let $H$ be a graph with a perfect matching. An edge of $H$
	is forbidden if and only if some barrier of $H$ contains
	both its ends.
\end{lem}

For each edge $uv$, $G-uv$ is connected by $3$-connectivity and has
a perfect matching, since one using another edge at $u$ avoids $uv$.
If $uv$ is non-removable, then $G-uv$ has a forbidden edge and hence a barrier spanning an edge by Lemma~\ref{lem:forbidden}.
Wu, Lu and Zhang~\cite{r13} studied barriers containing both ends of a forbidden edge of $G-uv$ for non-removable $uv$, and Xue and Lu~\cite{r14} studied barriers for removable $uv$. We treat both cases together.

\begin{lem}\label{lem:barrier}
Let $uv\in E(G)$ and let $B$ be a barrier of $G-uv$ with $|B|\geqs2$. Then $|B|\leqs3$, and $u,v$ lie in distinct components of $G-uv-B$. If $|B|=3$, both are isolated in $G-uv-B$ and hence have degree at most four in $G$.
In this case, if both have degree four, then
$N(u)\setminus\{v\}=N(v)\setminus\{u\}=B$.
\end{lem}
\begin{proof}
Put $k=|B|$. If $k=2$, restoring $uv$ makes $G-uv-B$ connected, so it joins the two odd components. Let $k\geqs3$. The graph $G-B$ has at least $k-1$ components. Each has at least three neighbors in $B$ by $3$-connectivity, and each vertex of $B$ meets at most two components by claw-freeness. Thus $3(k-1)\leqs2k$, forcing $k=3$ and equality.

Thus $G-B$ has two components, each adjacent to all of $B$.
Since $G-uv-B$ has at least three odd components, deleting $uv$ splits one component into $U,V$ containing $u,v$, respectively.
Let $R$ be the other component of $G-B$.
If $U\ne\{u\}$, both $U\setminus\{u\}$ and $V$ have at least two neighbors in $B$ by $3$-connectivity, as their only possible neighbor outside $B$ is $u$. Some vertex of $B$ therefore has neighbors in all three of $U\setminus\{u\},V,R$, forming a claw.
This proves $U=\{u\}$ and, by symmetry, $V=\{v\}$. The degree assertions follow.
\end{proof}

A set $S\subseteq V(H)$ \emph{separates} $u$ from $v$ in $H$ if $u$ and $v$ lie in distinct components of $H-S$.
Such a set is a \emph{separating set} for $u$ and $v$.
A \emph{$2$-vertex cut} is a pair of vertices whose deletion disconnects the graph.

\begin{lem}[{\cite[Corollary~22]{r14}}]\label{lem:two-cut}
	If $uv$ is removable but not $b$-invariant in $G$, then
	$G-uv$ has a $2$-vertex cut $S$ such that $G-uv-S$ has
	exactly two nontrivial components.
\end{lem}

We combine Lemmas~\ref{lem:barrier} and~\ref{lem:two-cut}
to obtain the following result.

\begin{lem}\label{lem:separate}
If $uv\in E(G)\setminus\I$, there is a set $S\subseteq V(G)\setminus\{u,v\}$
separating $u$ from $v$ in $G-uv$. Write $U,V$ for the components
of $G-uv-S$ containing $u,v$, respectively, identified with their
vertex sets. Then $N(u)\cap N(v)\subseteq S$ and one of the following holds.
\begin{enumerate}
\item[\rm(i)] $|S|=3$, $U=\{u\}$ and $V=\{v\}$.
\item[\rm(ii)] $|S|=2$, and $U$ and $V$ are the only components of $G-uv-S$. For every component $C$ of $G[U\setminus\{u\}]$, we have $N(V(C))=S\cup\{u\}$, and for every component $D$ of $G[V\setminus\{v\}]$, we have $N(V(D))=S\cup\{v\}$.
\end{enumerate}
For non-removable $uv$ we take $S$ to be a barrier of $G-uv$ spanning
an edge. For removable $uv$ we take $S$ as in {\rm(ii)} with $|U|,|V|>1$.
\end{lem}
\begin{proof}
	Suppose first that $uv$ is non-removable. Then $G-uv$ has a barrier $S$ spanning an edge. By Lemma \ref{lem:barrier}, $2\le |S|\le 3$, and $u$ and $v$ lie in distinct components of $G-uv-S$. If $|S|=3$, then $U=\{u\}$ and $V=\{v\}$, so (i) holds.
	
	If $uv$ is removable, choose $S$ as in Lemma~\ref{lem:two-cut}.
	Since $G-S$ is connected, $uv$ joins the two components of $G-uv-S$.
	
	In either case, $N(u)\cap N(v)\subseteq S$.
	If $|S|=2$, restoring $uv$ connects $G-uv-S$, so $U,V$ are its only components. By the $3$-connectivity of $G$, we have $N(V(C))=S\cup\{u\}$ for every component $C$ of $G[U\setminus\{u\}]$ and $N(V(D))=S\cup\{v\}$ for every component $D$ of $G[V\setminus\{v\}]$.
	Thus (ii) holds.
\end{proof}

\begin{cor}\label{cor:common}
If $uv\in E(G)$ and $|N(u)\cap N(v)|\geqs3$, then $uv\in\I$ if and
only if $\max\{d(u),d(v)\}\geqs5$.
\end{cor}
\begin{proof}
	Since $|N(u)\cap N(v)|\ge 3$, we have
	$\min\{d(u),d(v)\}\ge 4$.
	Suppose first that $\max\{d(u),d(v)\}\ge 5$.
	If $uv\notin I(G)$, then, by Lemma \ref{lem:separate}, only (i) can hold, since $|N(u)\cap N(v)|\ge 3$.
	It follows that $d(u)=d(v)=4$, a contradiction.
	Thus $uv\in I(G)$.
	
	Conversely, suppose that $uv\in I(G)$.
	Assume to the contrary that $d(u)=d(v)=4$.
	Then $N(u)\setminus\{v\}=N(v)\setminus\{u\}
	=\{a,b,c\}$.
	Since $G$ is claw-free, we may assume that $ab\in E(G)$.
	Clearly, $ab$ belongs to no perfect matching of $G-uv$,
	since both $u$ and $v$ would have to be matched to $c$.
	Thus $ab$ is a forbidden edge of $G-uv$,
	implying that $uv$ is non-removable,
	a contradiction.
	Hence $\max\{d(u),d(v)\}\ge 5$.
\end{proof}

\section{Edges at a noncubic vertex}\label{sec:local}

\begin{thm}\label{thm:independent}
Let $u\in V(G)$ with $d(u)\geqs4$. Then
\[
                   I_u=\{x\in N(u):ux\notin\I\}
\]
is an independent set in $G$.
\end{thm}

\begin{proof}
	For each $w\in I_{u}$, let $S_{w}$ be a separating set
	as in Lemma~\ref{lem:separate}, and let $U_{w}$ and $W_{w}$
	be the vertex sets of the components of $G-uw-S_{w}$
	containing $u$ and $w$, respectively.
	Suppose that $x,y\in I_{u}$ are adjacent.
	Then $y\in S_{x}$ and $x\in S_{y}$.
	
	Suppose first that $|S_{x}|=3$.
	Then $d(u)=4$ and $N[x]\subseteq N[u]$.
	We have $N[y]\nsubseteq N[u]$, since otherwise deleting
	the other two neighbors of $u$ would separate $\{u,x,y\}$
	from the rest of $G$.
	Thus $|S_{y}|=2$, say $S_{y}=\{x,r\}$.
	No vertex of $W_{y}\setminus\{y\}$ is adjacent to $x$,
	since otherwise it would also be adjacent to $u$.
	Thus $W_{y}=\{y\}$, since every component of
	$G[W_{y}\setminus\{y\}]$ must have $x$ as a neighbor by	Lemma~\ref{lem:separate}(ii). Hence $uy$ is non-removable and $S_{y}$ spans the edge $xr$, so $N[y]\subseteq N[u]$, a contradiction.
	
	Thus $|S_{x}|=2$ and, by symmetry, $|S_{y}|=2$.
	Let $S_{x}=\{y,p\}$ and $S_{y}=\{x,q\}$.
	Since $d(u)\ge4$, both $U_{x}$ and $U_{y}$ are nontrivial.
	By Lemma~\ref{lem:separate}(ii), $x$ has a neighbor
	in $U_{y}\setminus\{u\}$.
	If $W_{x}=\{x\}$, this neighbor must be $p$.
	Then $ux$ is non-removable by Lemma~\ref{lem:separate}, so $S_{x}$ spans the edge $yp$, contradicting $p\in U_{y}$.
	
	Thus $W_{x}\setminus\{x\}\ne\emptyset$.
	Choose neighbors $a\in U_{x}\setminus\{u\}$ and
	$c\in W_{x}\setminus\{x\}$ of $y$.
	Since $uc,ac\notin E(G)$, claw-freeness at $y$
	implies that $ua\in E(G)$.
	Hence $a\in S_{y}$, so $a=q$.
	By Lemma~\ref{lem:separate}(ii), every component of
	$G[W_{x}\setminus\{x\}]$ has both $y$ and $p$ as neighbors.
	It follows that $(W_{x}\setminus\{x\})\cup\{p\}
	\subseteq W_{y}$.
	Thus $x$ has no neighbor in $U_{y}\setminus\{u\}$,
	a contradiction.
\end{proof}

\begin{cor}\label{cor:degree}
If $d(u)\geqs4$, then $\db(u)\geqs d(u)-2$.
\end{cor}
\begin{proof}
Three vertices of $I_{u}$ would induce a claw together with $u$.
\end{proof}

\begin{cor}\label{cor:high}
If $d(u)\geqs7$, then $\db(u)\geqs d(u)-1$.
\end{cor}
\begin{proof}
If $x,y$ are distinct vertices of $I_{u}$, they are nonadjacent by Theorem~\ref{thm:independent}. 
Every other neighbor of $u$ is adjacent to $x$ or $y$
since $G$ is claw-free. By Corollary~\ref{cor:common},
$d(u)-2\leqs |N(u)\cap N(x)|+|N(u)\cap N(y)|\leqs4$,
a contradiction.
\end{proof}
\section{The global bound and sharpness}\label{sec:global}

We shall use the following two results of Xue and Lu.

\begin{lem}[{\cite[Corollary~27]{r14}}]\label{lem:cubic-removable}
	Every removable edge of $G$ incident with a cubic vertex is $b$-invariant.
\end{lem}

\begin{lem}[{\cite[Proposition~10]{r14}}]
	\label{lem:triangle-edge}
	Let $T$ be a triangle in $G$ containing a cubic
	vertex $u$. Then the unique edge incident with $u$
	and not in $T$ is non-removable.
\end{lem}

A \emph{diamond} is an induced subgraph of $G$
isomorphic to $K_{4}^{-}$, where $K_{4}^{-}$ is obtained
from $K_{4}$ by deleting an edge.
The two vertices of degree three in a diamond are called
its \emph{centers}, and the other two vertices are called its \emph{tips}.
A center or tip is called cubic if it has degree three in $G$.

\begin{lem}\label{lem:common}
Any two cubic vertices have at most one common neighbor.
\end{lem}

\begin{proof}
	Suppose two cubic vertices $a,b$ have common neighbors $p,q$.
	If $ab\in E(G)$, then deleting $p$ and $q$ isolates
	the edge $ab$, contradicting the $3$-connectivity of $G$.
	Thus $ab\notin E(G)$.
	Let $c$ and $d$ be the third neighbors of $a$ and $b$, respectively, possibly with $c=d$.
	Since $G$ is claw-free and $ab\notin E(G)$, every neighbor of $p$ or $q$ outside $\{a,b,p,q\}$ is adjacent to $a$ or $b$.
	Thus $N(\{a,b,p,q\})\subseteq\{c,d\}$,
	contradicting the $3$-connectivity of $G$.
\end{proof}

\begin{lem}\label{lem:diamond}
	Let $D$ be a diamond in $G$ with centers $u,y$ and
	tips $x,z$. Suppose that $d(u)=3$.
	Then $d(y)\ge4$, and every cubic neighbor of $y$
	belongs to $V(D)$.
	Moreover, $d_{b}(u)=0$ if $d(y)=4$, and
	$d_{b}(u)=1$ if $d(y)\ge5$.
	If $N(y)=\{u,x,z,t\}$, then $t$ is adjacent to at
	least one of $x$ and $z$. Each tip adjacent to $t$
	is noncubic and has $u$ as its only cubic neighbor.
\end{lem}

\begin{proof}
	By Lemma~\ref{lem:common}, $d(y)\ge4$.
	Let $t\in N(y)\setminus V(D)$.
	By claw-freeness at $y$, $t$ is adjacent to at least
	one of $x$ and $z$, say $x$.
	Since $u$ and $t$ have two common neighbors $x,y$,
	$t$ is noncubic by Lemma~\ref{lem:common}.
	
	Since $yz,xy\in E(G)$, Lemma~\ref{lem:triangle-edge} implies that both $ux$ and $uz$ are non-removable.
	If $d(y)=4$, then $xt$ belongs to no perfect matching
	of $G-uy$, since both $u$ and $y$ would have to be
	matched to $z$. Thus $d_{b}(u)=0$.
	Now suppose $d(y)\geqs5$, ruling out case (i) of
	Lemma~\ref{lem:separate}. If $uy$ were non-removable, the barrier in case (ii) would consist of the two common neighbors $x,z$ and would span an edge, contrary to $xz\notin E(G)$.
	Thus $uy$ is removable and hence $b$-invariant by
	Lemma~\ref{lem:cubic-removable}, giving $d_{b}(u)=1$.
	
	Suppose that $d(y)=4$ and $xt\in E(G)$.
	If $x$ is cubic, deleting $z,t$ separates $\{u,x,y\}$
	from the rest of $G$, a contradiction.
	By claw-freeness at $x$, $L=N(x)\setminus\{u,y\}$
	is a clique containing $t$.
	If some $q\in L$ is cubic, then $q\ne t$ and
	$N(q)=\{x,t,r\}$. Since $L$ is a clique,
	$L\setminus\{q\}\subseteq N(q)\setminus\{x\}
	=\{t,r\}$,
	so $L\subseteq\{t,q,r\}$.
	Since $yq\notin E(G)$, every other neighbor of $t$
	is adjacent to $y$ or $q$ by claw-freeness.
	Thus $N(\{u,y,x,t,q\})\subseteq\{z,r\}$,
	contradicting the $3$-connectivity of $G$.
\end{proof}

\begin{lem}\label{lem:triangle}
Let $uvw$ be the unique triangle containing a cubic vertex $u$.
If $d(v)\geqs4$, then $uv\in\I$. If $v$ is cubic and also belongs
to no other triangle, let $a,b$ be the respective neighbors of $u,v$
outside $uvw$. Then $uv$ is non-removable if and only if $ab\in E(G)$.
\end{lem}

\begin{proof}
Let $a$ be the neighbor of $u$ outside $uvw$.
If $v$ is cubic, assume that $uvw$ is also its unique triangle.
Suppose that $uv$ is non-removable. By Lemma~\ref{lem:separate}, we may choose a barrier $S$ of $G-uv$ spanning an edge such that $2\leqs |S|\leqs3$ and $w\in S$.

Suppose first that $|S|=2$, say $S=\{w,p\}$.
Then $wp\in E(G)$, so $p\ne a$ and, in the cubic case, $p\ne b$. Hence $|U|,|V|\ge2$, where $U$ and $V$ are as in Lemma~\ref{lem:separate}.
By Lemma~\ref{lem:separate}(ii), $w$ has neighbors
$s\in U\setminus\{u\}$ and $t\in V\setminus\{v\}$. Since $G$ is claw-free and $ut,st\notin E(G)$,
we have $us\in E(G)$, contradicting the uniqueness
of the triangle containing $u$.

Thus $|S|=3$. By Lemma~\ref{lem:separate}(i),
both $u$ and $v$ are isolated in $G-uv-S$,
so $a\in S$.
If $d(v)\ge4$, then $S=N(v)\setminus\{u\}$,
contradicting $av\notin E(G)$.
Thus $uv$ is removable in this case. Since $u$ is cubic,
$uv$ is $b$-invariant by Lemma~\ref{lem:cubic-removable}.

If $d(v)=3$, then $a\ne b$ by Lemma~\ref{lem:common},
so $S=\{w,a,b\}$. Since $aw,bw\notin E(G)$ and $S$ spans an edge, we have $ab\in E(G)$.
Conversely, if $ab\in E(G)$, no perfect matching of $G-uv$ can contain $ab$, since both $u$ and $v$ would have to be matched to $w$. Hence $uv$ is non-removable.
\end{proof}

We first prove a uniform bound for $n\geqs8$.
The proof identifies the only configuration that can prevent the stronger bound $3n/4$.

\begin{thm}\label{thm:five}
Every claw-free brick of order $n\geqs8$ has at least $5n/8$
$b$-invariant edges.
\end{thm}
\begin{proof}
To measure the excess over $3n/4$, assign each vertex $v$ the initial weight $w(v)=2d_{b}(v)-3$. Then
\begin{equation}\label{eq:weight}
 \sum_{v\in V(G)}w(v)=4|\I|-3n,\qquad
 w(v)\geqs2d(v)-7\quad\text{if }d(v)\geqs4,
\end{equation}
by double counting and Corollary~\ref{cor:degree}.
We transfer weight from noncubic vertices to cubic vertices, preserving the total weight. A vertex of weight $-k<0$ has a \emph{deficit} of $k$ units.
Since $G$ is claw-free, the neighborhood of a cubic vertex induces a triangle, a path of length two, or an edge and an isolated vertex.

\step{Cubic vertices in $K_4$}
For each such vertex $u$, $N(u)$ is a clique, so no edge
incident with $u$ is removable by Lemma~\ref{lem:triangle-edge}. Thus $d_{b}(u)=0$ and $w(u)=-3$.
By Lemma~\ref{lem:common}, the three neighbors of $u$
are noncubic, and each transfers one unit to $u$.
Since these cubic vertices are pairwise nonadjacent,
each noncubic vertex $v$ has at most two such neighbors
by claw-freeness.
If $v$ has two such neighbors, their copies of $K_{4}$ meet only at $v$ by Lemma~\ref{lem:common}. Hence $d(v)\geqs6$ and $w(v)\geqs5$ in this case.

\step{Diamonds with a cubic center}
Use the notation of Lemma~\ref{lem:diamond}. By Lemma~\ref{lem:common}, at most one of $x$ and
$z$ is cubic, since they have two common neighbors $u$ and $y$. We call the set consisting of $u$ and the cubic tip, if any, the \emph{cubic group} of $D$.
If there is a cubic tip, label it $z$ and let $h$ be its
third neighbor. Applying Lemma~\ref{lem:triangle-edge} at $u$ and $z$, respectively, we see that $uz$ and $zh$ are non-removable. If $yh\notin E(G)$, then $uyz$ is the only triangle containing $z$, so $d_{b}(z)=1$ by
Lemma~\ref{lem:triangle}. In this case, $u$ is the only
possible cubic center of a diamond with tip $z$.
Otherwise, $z$ and $y$ are the centers of a diamond with
tips $u,h$. Since $u$ and $h$ share $y,z$, $h$ is noncubic
by Lemma~\ref{lem:common}. Thus $z$ gives the same group
$\{u,z\}$. Since $h$ is adjacent to the cubic tip $z$ of $D$, Lemma~\ref{lem:diamond} rules out $d(y)=4$.
Thus $d(y)\geqs5$, and applying the lemma to the diamond
with centers $z,y$ gives $d_{b}(z)=1$.

The groups are equal or disjoint. Process each distinct group once.
By Lemma~\ref{lem:diamond}, $u$ has deficit one if $d(y)\geqs5$ and three if $d(y)=4$. A cubic tip, if present, has deficit one.

If $d(y)\geqs5$, transfer one unit from $y$ to each group member, which is possible since $w(y)\geqs3$.
Otherwise, $d(y)=4$.
Let $t$ be the unique neighbor of $y$ outside the diamond and put $P=N(t)\cap\{x,z\}$.
By Lemma~\ref{lem:diamond}, $P\ne\emptyset$ and every tip in $P$ is noncubic. Thus we may assume that $x\in P$.
If $|P|=2$, each of $x,y,z$ transfers one unit to $u$.
If $P=\{x\}$ and $d(x)\geqs5$, then $w(x)\geqs3$ and $w(y)\geqs1$. Transfer three units from $x$ to $u$ and, if $z$ is cubic, one unit from $y$ to $z$.

In the remaining case, $d(y)=d(x)=4$ and $P=\{x\}$.
We call a diamond $D$ with a cubic center $u$ and these
properties a \emph{deficient diamond}. Let $q$ be the fourth neighbor of $x$. Then
\begin{equation}\label{eq:diamond}
	N(u)=\{x,y,z\},\quad
	N(y)=\{u,x,z,t\},\quad
	N(x)=\{u,y,t,q\},\quad
	zt\notin E(G).
\end{equation}
Since $G$ is claw-free, $tq\in E(G)$.
We call $\{t,q\}$ the \emph{auxiliary pair} of $D$.
Transfer one unit from each of $x$ and $y$ to $u$.
This leaves a deficit of one unit at $u$ and
one at $z$ if it is cubic (see Figure~\ref{fig:diamond}).
\begin{figure}[!htb]
\centering
\begin{tikzpicture}[x=1.22cm,y=.97cm,font=\small]
\coordinate (z) at (0,0); \coordinate (u) at (1,1);
\coordinate (y) at (1,-1); \coordinate (x) at (2,0);
\coordinate (t) at (3,-1); \coordinate (q) at (4,0);
\draw (u)--(z)--(y)--(u)--(x)--(y)--(t)--(x)--(q)--(t);
\foreach \v/\pos in {z/left,u/above,y/below,x/above,t/below,q/right}{
 \node[point] at (\v){};\node[\pos,inner sep=4pt] at (\v){$\v$};}
\node[aux] at (t){}; \node[aux] at (q){};
\end{tikzpicture}
\caption{A deficient diamond with centers $u,y$, tips $x,z$ and auxiliary pair $\{t,q\}$. Only the required edges are shown.}
\label{fig:diamond}
\end{figure}
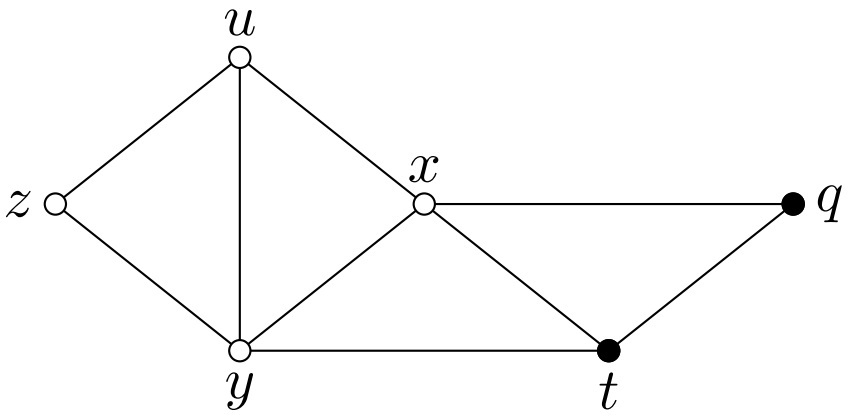
\step{Other cubic vertices}
Let $T$ be the unique triangle of a remaining cubic vertex $u$ and $a$ its neighbor outside $T$. A cubic vertex of $T$ in another triangle would lie in a $K_{4}$ or be a diamond center, so $u$ would already have been treated.
By Lemma~\ref{lem:triangle-edge}, $ua$ is non-removable.
If $r$ of the two edges of $T$ incident with $u$ are
non-removable, then $d_{b}(u)=2-r$ by Lemma~\ref{lem:cubic-removable}.
Thus $w(u)=1-2r$. We need only consider $r>0$.

Choose a non-removable edge $uv$ of $T$. By Lemma~\ref{lem:triangle},
$v$ is cubic and its outside neighbor $b$ is adjacent to $a$.
Since neither $ua$ nor $vb$ lies in a triangle and
$G$ is claw-free, we obtain a common clique
$K=N[a]\setminus\{u\}=N[b]\setminus\{v\}$.
Indeed, each set is a clique containing $a,b$, and $ub,va\notin E(G)$.
Let $s$ be the third vertex of $T$. If $|K|\leqs3$, deleting $s$
and $K\setminus\{a,b\}$ disconnects $G$. If $|K|=4$ and one of the two vertices in $K\setminus\{a,b\}$ is cubic, deleting the other one and $s$ again disconnects $G$. Hence every vertex of $K$ is noncubic.
If $r=2$, the same argument for $us$ shows that $s$ is cubic and its neighbor outside $T$ lies in $K$. These three outside neighbors are distinct by Lemma~\ref{lem:common}, as each pair of vertices of $T$ already shares a neighbor in $T$.
Thus $|K|\geqs5$, since otherwise the fourth vertex of $K$ would separate $T$ and its neighbors from the rest of $G$.
In either case, $d(a)=|K|\geqs r+3$.
It follows from~\eqref{eq:weight} that
$w(a)\geqs2d(a)-7\geqs2r-1$.
Transfer $2r-1$ units from $a$ to $u$.

\step{Counting}
In the last case, $u$ is the only cubic neighbor of $a$.
By Lemma~\ref{lem:diamond}, each vertex supplying weight
to a cubic group has no cubic neighbor outside it.
Thus the above transfers do not conflict.

In a deficient diamond, $d(y)=4$, so a cubic tip cannot
itself be a diamond center. Since each cubic center uniquely
determines its diamond, distinct deficient diamonds
determine disjoint cubic groups.

Let $m_i$ count deficient diamonds with $i$ cubic tips, $i=0,1$.
For each take the set $\{u,x,y\}$ and include $z$ if it is cubic.
These sets are disjoint: the cubic groups are disjoint, and neither $x$ nor $y$ has a cubic neighbor outside its own group. Thus $3m_0+4m_1\leqs n$. The only outstanding deficits give
\begin{equation}\label{eq:bound}
 4|\I|-3n\geqs -m_0-2m_1
    \geqs -\tfrac12(3m_0+4m_1)\geqs -n/2.
\end{equation}
Hence $|\I|\geqs5n/8$.
\end{proof}

\begin{proof}[Proof of Theorem~\ref{thm:main}]
For $n=8,10$, Theorem~\ref{thm:five} gives
$|\I|\geqs\lceil5n/8\rceil=n-3$. Assume $n\geqs12$.
It suffices to cover the remaining deficits in the preceding proof.
For each deficient diamond $D$, use the notation of
\eqref{eq:diamond} and let $\{t,q\}$ be its auxiliary pair.
Let $A=N(t)\setminus\{x,y,q\}$ and $B=N(q)\setminus\{x,t\}$.
By Lemma~\ref{lem:diamond}, $u$ is the only cubic neighbor of $x$.
Thus $t,q$ are noncubic, so $|A|=d(t)-3\geqs1$ and
$|B|=d(q)-2\geqs2$. Since $y$ has no neighbor in $A\cup\{q\}$, claw-freeness at $t$ gives $A\subseteq B$. Similarly, $B$ is a clique since $x$ has no neighbor in $B$.

We show that $t$ and $q$ each retain at least one unit.
If some $a\in A$ is cubic, then $|B|=2$ since $B$ is a clique and $a$ is adjacent to both $t$ and $q$. Let $B=\{a,c\}$. Then $G-\{z,c\}$ is disconnected, a contradiction.
Hence $t$ has no cubic neighbor.

If $q$ has no cubic neighbor, it has supplied no weight
and retains at least one unit by~\eqref{eq:weight}.
Otherwise, let $b$ be a cubic neighbor of $q$.
Then $b\in B\setminus A$ and $|B|\leqs3$.
If $|B|=2$, write $A=\{a\}$, $B=\{a,b\}$ and let $c$ be the third neighbor of $b$ besides $q,a$. Since $tb\notin E(G)$, claw-freeness at $a$ gives $N(a)\setminus\{t,q,b\}\subseteq\{x,y,c\}$.
Then $G-\{z,c\}$ is disconnected, a contradiction.
Thus $|B|=3$ and $b$ lies in the $K_{4}$ induced by
$B\cup\{q\}$. Since $x$ and $t$ are noncubic,
Lemma~\ref{lem:common} implies that $b$ is the only
cubic neighbor of $q$. Since $N(b)$ is a clique,
$b$ cannot be a diamond center.
Moreover, $d(q)=5$, so $q$ had at least three units
and supplied only one.

Thus both $t$ and $q$ retain at least one unit of weight.
Neither belongs to a deficient diamond, since neither
is adjacent to a cubic diamond center.

We next show that the auxiliary pairs of distinct
deficient diamonds are disjoint.
Let $D'$ be another deficient diamond with the corresponding primed notation. Both auxiliary pairs avoid both diamonds, and $\{x,y\}\cap\{x',y'\}=\emptyset$ by the count above.
If $t=t'$, then $y'\in A\subseteq B$, contradicting
$q\notin N(y')=\{u',x',z',t'\}$.
If $t=q'$ but $q\ne t'$, then $y,q\in B'=N(q')\setminus\{x',t'\}$, contrary to $yq\notin E(G)$ since $B'$ is a clique.
Thus $t=q'$ implies $q=t'$, and conversely by symmetry.

Suppose the pairs intersect. Then $q=q'$ or
$\{t,q\}=\{t',q'\}$. Put $Q=\{t,q\}\cup\{t',q'\}$ and
$X=V(D)\cup V(D')\cup Q$. Since $|Q|\leqs3$, we have
$|X|\leqs11<n$.
In either case $q\in\{t',q'\}$, so $x'q\in E(G)$ and $x'\in B$.
As $B$ is a clique, $A\subseteq B\subseteq N[x']\subseteq X$.
Similarly, $A'\subseteq B'\subseteq X$.
Only $z,z'$ can have neighbors outside $X$.
Hence $G-\{z,z'\}$ is disconnected, a contradiction.

We can now transfer one unit from $t$ to $u$ and, if $z$ is cubic, one from $q$ to $z$ for each deficient diamond.
All final weights are nonnegative.
By~\eqref{eq:weight}, $|\I|\geqs3n/4$.
\end{proof}

We now establish the sharpness of the bounds in
Theorem~\ref{thm:main} by constructing two families
of claw-free bricks.

\begin{figure}[!htb]
\centering
\begin{tikzpicture}[
	vertex/.style={circle, draw, fill=white, inner sep=1pt},
	bedge/.style={line width=1.2pt}
	]
	\begin{scope}[xshift=0cm,yshift=0cm]
		\node[vertex,label=above:$u_{1}$] (u1) at (-3,1) {};
		\node[vertex,label=above:$u_{2}$] (u2) at (-1.5,1) {};
		\node[vertex,label=above:$u_{3}$] (u3) at (0,1) {};
		\node[vertex,label=above:$u_{4}$] (u4) at (1.5,1) {};
		\node[vertex,label=below:$v_{1}$] (v1) at (-3,-0.5) {};
		\node[vertex,label=below:$v_{2}$] (v2) at (-1.5,-0.5) {};
		\node[vertex,label=below:$v_{3}$] (v3) at (0,-0.5) {};
		\node[vertex,label=below:$v_{4}$] (v4) at (1.5,-0.5) {};
		\draw (u1)--(u2) (u2)--(u3)
		(v2)--(v3) (v3)--(v4)
		(u1)--(v2) (u1)--(v1)
		(u3)--(v4) (u4)--(v4) (v1)--(u4);
		\draw[bedge] (v1)--(v2) (u2)--(v3)
		(u2)--(v2) (u3)--(v3) (u3)--(u4);
		\node at (-0.75,-1.5) {$G'_{4}$};
	\end{scope}
	
	\begin{scope}[xshift=7cm,yshift=0cm]
		\node[vertex,label=above:$u_{1}$] (u1) at (-3,1) {};
		\node[vertex,label=above:$u_{2}$] (u2) at (-1.5,1) {};
		\node[vertex,label=above:$u_{3}$] (u3) at (0,1) {};
		\node[vertex,label=above:$u_{4}$] (u4) at (1.5,1) {};
		\node[vertex,label=above:$u_{5}$] (u5) at (3,1) {};
		\node[vertex,label=below:$v_{1}$] (v1) at (-3,-0.5) {};
		\node[vertex,label=below:$v_{2}$] (v2) at (-1.5,-0.5) {};
		\node[vertex,label=below:$v_{3}$] (v3) at (0,-0.5) {};
		\node[vertex,label=below:$v_{4}$] (v4) at (1.5,-0.5) {};
		\node[vertex,label=below:$v_{5}$] (v5) at (3,-0.5) {};
		\draw (u1)--(u2) (u2)--(u3) (u3)--(u4) (v2)--(v3) (v3)--(v4) (v4)--(v5)
		(u1)--(v2) (u4)--(v5) (v1)--(u5) (u1)--(v1) (u5)--(v5);
		\draw[bedge] (v1)--(v2) (u2)--(v3) (u3)--(v4)
		(u4)--(u5) (u2)--(v2) (u3)--(v3) (u4)--(v4);
		\node at (0,-1.5) {$G'_{5}$};
	\end{scope}
	
	\begin{scope}[xshift=3cm,yshift=-4cm]
		\node[vertex,label=above:$u_{1}$] (u1) at (-3.75,1) {};
		\node[vertex,label=above:$u_{2}$] (u2) at (-2.25,1) {};
		\node[vertex,label=above:$u_{3}$] (u3) at (-0.75,1) {};
		\node[vertex,label=above:$u_{4}$] (u4) at (0.75,1) {};
		\node[vertex,label=above:$u_{5}$] (u5) at (2.25,1) {};
		\node[vertex,label=above:$u_{6}$] (u6) at (3.75,1) {};
		\node[vertex,label=below:$v_{1}$] (v1) at (-3.75,-0.5) {};
		\node[vertex,label=below:$v_{2}$] (v2) at (-2.25,-0.5) {};
		\node[vertex,label=below:$v_{3}$] (v3) at (-0.75,-0.5) {};
		\node[vertex,label=below:$v_{4}$] (v4) at (0.75,-0.5) {};
		\node[vertex,label=below:$v_{5}$] (v5) at (2.25,-0.5) {};
		\node[vertex,label=below:$v_{6}$] (v6) at (3.75,-0.5) {};
		\draw (u1)--(u2) (u2)--(u3) (u3)--(u4) (u4)--(u5) (v2)--(v3) (v3)--(v4) (v4)--(v5) (v5)--(v6)
		(u1)--(v1) (u1)--(v2) (u5)--(v6) (u6)--(v6) (v1)--(u6);
		\draw[bedge] (v1)--(v2) (u2)--(v3) (u3)--(v4) (u4)--(v5) (u2)--(v2) (u3)--(v3)
		(u4)--(v4) (u5)--(v5) (u5)--(u6);
		\node at (0,-1.5) {$G'_{6}$};
	\end{scope}
\end{tikzpicture}
\caption{The graphs $G'_{4}$, $G'_{5}$ and $G'_{6}$. Thick edges indicate $b$-invariant edges.}
\label{fig:path}
\end{figure}
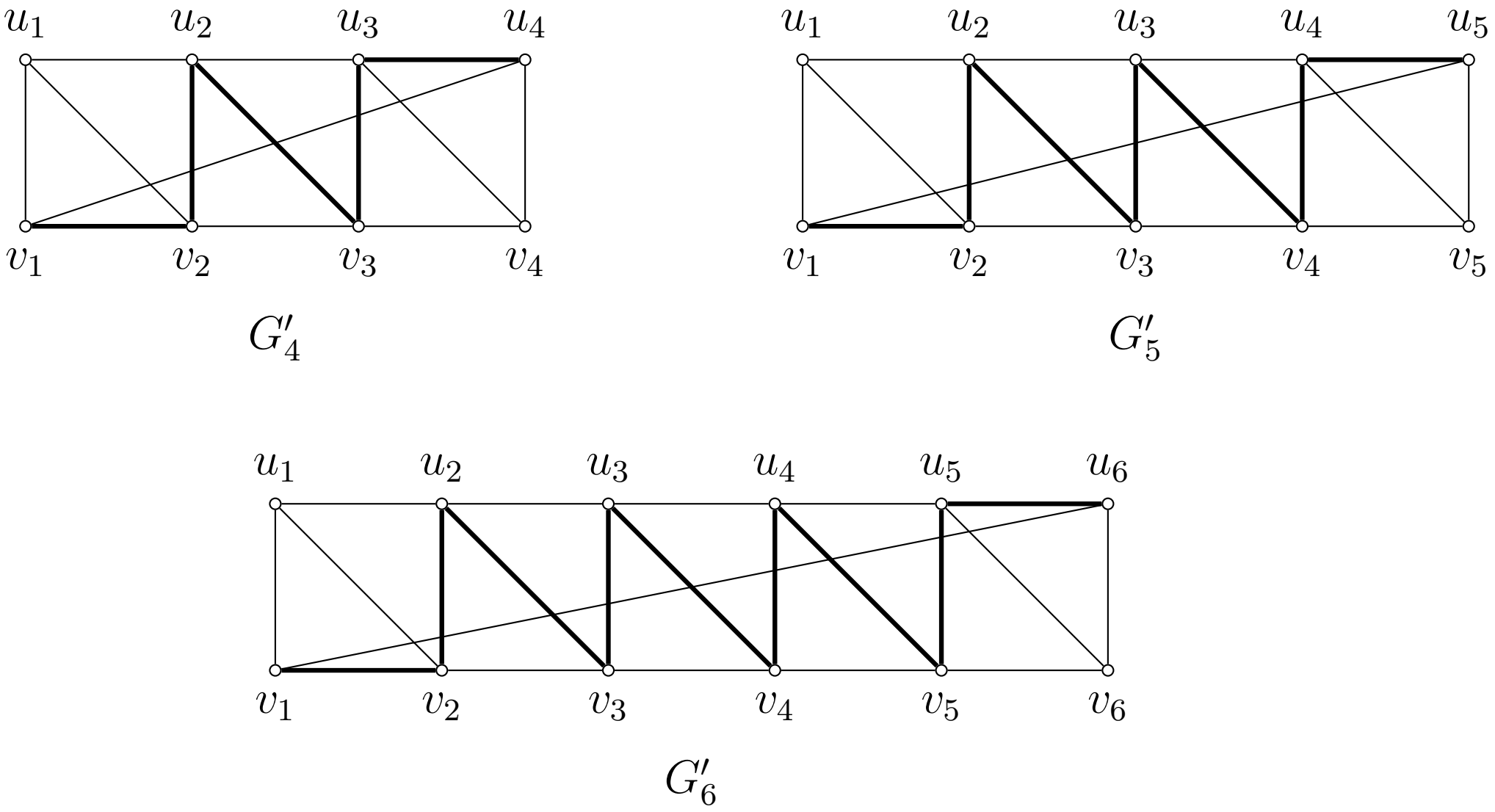

For $t\geqs4$, let $G'_{t}$ be the graph obtained
from two vertex-disjoint paths $u_{1}u_{2}\cdots u_{t}$
and $v_{1}v_{2}\cdots v_{t}$ by adding the edges
$u_{i}v_{i}$ for $1\leqs i\leqs t$,
$u_{i}v_{i+1}$ for $1\leqs i\leqs t-1$,
and $v_{1}u_{t}$ (see Figure~\ref{fig:path}).

\begin{thm}\label{thm:path}
The graph $G'_t$ is a claw-free brick with exactly $2t-3$
$b$-invariant edges. Moreover, a claw-free brick $G$ of order $n\geqs8$
satisfies $|\I|=5n/8$ if and only if $G\cong G'_4$.
\end{thm}

\begin{proof}
Let $n=2t$. For $1\leqs i\leqs t$, set
$w_{2i-1}=v_{i}$ and $w_{2i}=u_{i}$.
Clearly, $G'_{t}$ is claw-free.
Let $P=w_{1}\cdots w_{n}$ and $C=w_{1}\cdots w_{n}w_{1}$.
If two nonconsecutive vertices of $P$ are deleted,
the remaining vertices in their original order form a path in $G'_{t}$.
If two consecutive vertices of $P$ are deleted,
the remaining vertices of $C$ form a path.
Thus $G'_{t}$ is $3$-connected and hence a brick
by Theorem~\ref{thm:plummer}.

The first and last four vertices of $P$ induce diamonds
with centers $w_{2},w_{3}$ and $w_{n-1},w_{n-2}$, respectively.
Since $d(w_{3})=d(w_{n-2})=4$, Lemma~\ref{lem:diamond}
gives $d_{b}(w_{2})=d_{b}(w_{n-1})=0$.
As $w_{2}$ and $w_{n-1}$ are cubic, all six edges incident with either vertex are non-removable by Lemma~\ref{lem:cubic-removable}.
Since $w_{2}w_{3}\in E(G'_{t})$, Lemma~\ref{lem:triangle-edge} at $w_{1}$ also shows that $w_{1}w_{n}$ is non-removable.
For $1\leqs j\leqs n-2$, let $e_{j}=w_{j}w_{j+2}$.
We show that $e_{i}$ is removable but not $b$-invariant
for $3\leqs i\leqs n-4$. Every edge of $C$ lies in a perfect matching of $C$.
For each remaining $e_{j}$, some $e_{k}$ with $|j-k|=1$
also remains, since $3\leqs i\leqs n-4$.
Together they cover four consecutive vertices of $C$.
Matching the rest along $C$ shows that $G'_{t}-e_{i}$ is matching covered.

Let $r$ be the odd integer in $\{i,i+1\}$ and $X=\{w_{1},\ldots,w_{r}\}$.
In $G'_{t}-e_{i}$, all edges of $\partial(X)$ except
$w_{1}w_{n}$ are incident with $w_{i+1}$.
Thus every perfect matching meets $\partial(X)$ in at most two edges and hence in exactly one since $|X|$ is odd.
Therefore, $\partial(X)$ is tight.
Since both shores contain triangles, Lemma~\ref{lem:tight-bricks} gives $b(G'_{t}-e_{i})\geqs2$, so $e_{i}$ is not $b$-invariant.

The seven non-removable edges and the edges
$e_{3},\ldots,e_{n-4}$ together account for exactly two edges incident with each vertex of degree four.
Since every remaining edge has a degree-four end, it is $b$-invariant by Corollary~\ref{cor:degree}.
Thus $G'_{t}$ has exactly
$(2n-2)-7-(n-6)=n-3$ $b$-invariant edges.

Now suppose a claw-free brick $G$ of order $n\geqs8$ satisfies $|\I|=5n/8$. Then $n=8$ by Theorem~\ref{thm:main}.
Equality throughout~\eqref{eq:bound} gives $m_{0}=0$ and
$m_{1}=2$. Thus two disjoint deficient diamonds $D,D'$ with cubic tips $z,z'$ cover $V(G)$. Label $D$ as in~\eqref{eq:diamond}, using $s$ for $t$, and denote the corresponding vertices of $D'$ by $u',x',y',z'$.
By Lemma~\ref{lem:diamond}, $s,q$ are noncubic, so $\{s,q\}=\{x',y'\}$.
Since $s$ has two neighbors $x,y$ outside the second diamond, $s=x'$ and $q=y'$. The remaining edge is $zz'$. The order $z,u,y,x,x',y',u',z'$ identifies $G$ with $G'_{4}$.
The converse follows from the count above.
\end{proof}

Thus $G'_{4},G'_{5},G'_{6}$ attain the bound in
Theorem~\ref{thm:main} for $n=8,10,12$, respectively.
The next construction attains $3n/4$ for every multiple
of eight with $n\geqs16$.

\begin{thm}\label{thm:cliques}
Let $F$ be a loopless $3$-edge-connected cubic multigraph.
Replace each vertex by a copy of $K_{4}$, attaching its three incident edges to distinct vertices, called \emph{attachment vertices}.
The resulting graph $G$ is a claw-free brick whose $b$-invariant edges are precisely the edges between attachment vertices within each copy.
Hence $|\I|=3|V(G)|/4$.
\end{thm}
\begin{proof}
Clearly, $G$ is simple and claw-free.
Deleting any two vertices leaves each copy connected
and removes at most two edges joining distinct copies.
Since $F$ is $3$-edge-connected, $G$ is $3$-connected
and hence a brick by Theorem~\ref{thm:plummer}.

Let $e$ join different copies, and denote the corresponding edge of $F$ by $f$. Every edge within a copy extends to a perfect matching of $G-e$ by choosing a perfect matching in each copy. Every edge of $F-f$ lies on a cycle, possibly of length two, since $F-f$ is bridgeless. Taking the edges of $G-e$ corresponding to that cycle leaves two or four vertices in each copy, which can be matched internally. Hence $e$ is removable.

Let $K_{i}$ be a copy with vertices $u_{i},x_{i},y_{i},z_{i}$, where $u_{i}$ is cubic and $x_{i}$ is an end of $e$.
Put $X=\{u_{i},x_{i},y_{i}\}$. In $G-e$, the only neighbor of either $u_{i}$ or $x_{i}$ outside $X$ is $z_{i}$.
Thus no perfect matching meets $\partial(X)$ in three edges.
Since $|X|=3$, the cut is tight. Both shores contain triangles, so $b(G-e)\geqs2$ by Lemma~\ref{lem:tight-bricks}. Hence $e$ is not $b$-invariant.

The neighbors of each cubic vertex form a clique, so its incident edges are non-removable by Lemma~\ref{lem:triangle-edge}.
Each attachment vertex has degree four. By Corollary~\ref{cor:degree}, its edges to the other two attachment vertices in its copy are $b$-invariant.
\end{proof}

\begin{figure}[!htb]
	\centering
	\begin{tikzpicture}[font=\small,x=1cm,y=1cm]
		\foreach \t/\offset in {1/0,3/4.5}{
			\begin{scope}[shift={(\offset,0)}]
				\foreach \i in {1,...,\t}{
					\foreach \row/\sign/\pr in {a/1/{},b/-1/{\prime}}{
						\begin{scope}[shift={({3.3*(\i-1)},0)},yscale=\sign]
							\coordinate (\row u\i) at (0,2.4);
							\coordinate (\row x\i) at (-1.04,1.52);
							\coordinate (\row y\i) at (0,.64);
							\coordinate (\row z\i) at (1.04,1.52);
							\draw (\row x\i)--(\row u\i)--(\row z\i) (\row u\i)--(\row y\i);
							\draw[inv] (\row x\i)--(\row z\i)--(\row y\i)--cycle;
						\end{scope}
					}
				}
				\draw (ax1)--(bx1) (az\t)--(bz\t) (ay\t)--(by1);
				\ifnum\t>1
				\foreach \i in {1,2}{
					\pgfmathtruncatemacro{\j}{\i+1}
					\draw (az\i)--(ax\j) (bz\i)--(bx\j) (ay\i)--(by\j);
				}
				\fi
				\foreach \i in {1,...,\t}{
					\foreach \row/\side/\pr in {a/above/{},b/below/{\prime}}{
						\foreach \v in {x,y,z,u}{\node[point] at (\row\v\i){};}
						\node[\side] at (\row u\i){$u_{\i}^{\pr}$};
						\node[\side,xshift=-5.5pt,inner sep=2.2pt] at (\row x\i){$x_{\i}^{\pr}$};
						\node[\side,xshift=5.5pt,inner sep=2.2pt] at (\row z\i){$z_{\i}^{\pr}$};
						\def\yside{left}\def\lowerrow{b}
						\ifnum\i=\t\relax\def\yside{right}\fi
						\ifx\row\lowerrow\ifnum\i>1\relax\def\yside{right}\fi\fi
						\node[\yside,inner sep=4pt] at (\row y\i){$y_{\i}^{\pr}$};
					}
				}
				\node at ({1.65*(\t-1)},-3.30){$G''_{\t}$};
			\end{scope}
		}
	\end{tikzpicture}
	\caption{The graphs $G''_1$ and $G''_3$. Thick edges are $b$-invariant.}
	\label{fig:cliques}
\end{figure}
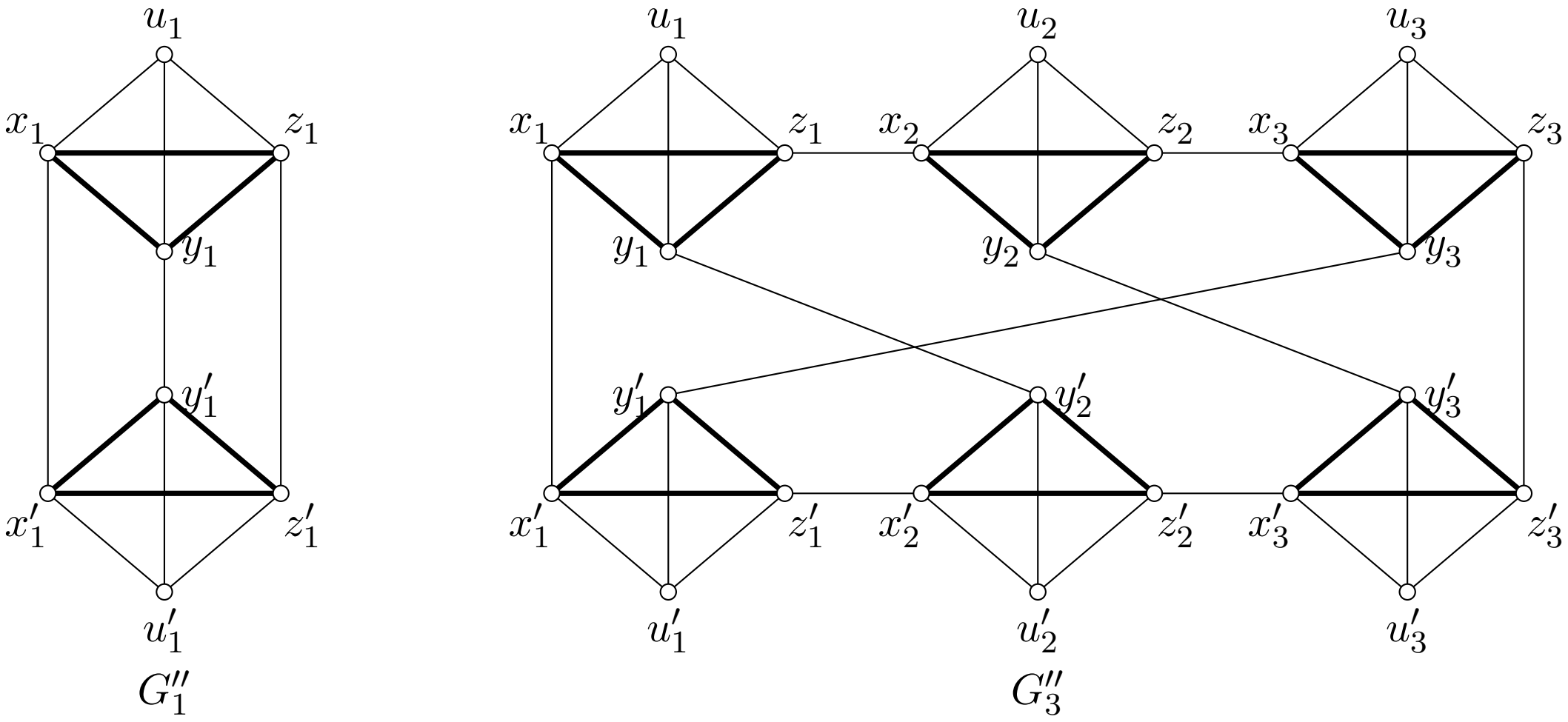

To construct $G''_{t}$ for $t\geqs1$ (Figure~\ref{fig:cliques}), take $2t$ disjoint copies $K_{i},K'_{i}$ of $K_{4}$ with $V(K_{i})=\{u_{i},x_{i},y_{i},z_{i}\}$ and
$V(K'_{i})=\{u'_{i},x'_{i},y'_{i},z'_{i}\}$ for $1\leqs i\leqs t$.
Add $z_{i}x_{i+1}$, $z'_{i}x'_{i+1}$ and $y_{i}y'_{i+1}$ for $1\leqs i<t$, together with $x_{1}x'_{1}$, $y_{t}y'_{1}$ and $z_{t}z'_{t}$.
Contract $K_{i},K'_{i}$ to $a_{i},a'_{i}$, respectively, to obtain a cubic multigraph $F$.
For $t=1$, $F$ has two vertices joined by three parallel edges.
For $t\geqs2$, $F$ is the union of the Hamiltonian cycle
$C=a_{1}\cdots a_{t}a'_{t}\cdots a'_{1}a_{1}$ and the perfect matching
$M=\{a_{i}a'_{i+1}:1\leqs i<t\}\cup\{a_{t}a'_{1}\}$.

If $F$ has a cut of size at most two, then $t\geqs2$ and the cut consists of two edges of $C$. Thus each shore induces a path in $C$ and no edge of $M$ crosses the cut. The shore $X$ avoiding both ends of $a_{t}a'_{1}\in M$ lies in one component of $C-\{a_{t},a'_{1}\}$, so $M$ matches every vertex of $X$ outside $X$, a contradiction.
Thus $F$ is $3$-edge-connected. By Theorem~\ref{thm:cliques},
$G''_{t}$ has $8t$ vertices and $6t$ $b$-invariant edges, attaining the bound in Theorem~\ref{thm:main} for $t\geqs2$.

\end{document}